\documentclass[a4paper,fleqn]{cas-sc}

\usepackage[square,sort,comma,numbers]{natbib}
\usepackage{amsthm,bm}
\usepackage{cleveref}

\newcommand*\dif{\mathop{}\!\mathrm{d}}
\newcommand{\RR}{\mathbb{R}}
\newcommand{\CC}{\mathbb{C}}
\newcommand{\Nedh}{N_h}
\newcommand{\RTh}{RT_h}
\DeclareMathOperator{\diam}{diam}
\DeclareMathOperator{\dive}{div}
\DeclareMathOperator{\crl}{curl}
\newcommand{\veps}{\varepsilon}
\newcommand{\vepsi}{\varepsilon^{-1}}
\newcommand{\mui}{\mu^{-1}}
\newcommand{\bfu}{\bm{u}}
\newcommand{\bfv}{\bm{v}}
\newcommand{\bfomeg}{\bm{\omega}}
\newcommand{\bfxi}{\bm{\xi}}
\newcommand{\bftau}{\bm{\tau}}
\newcommand{\bfn}{\bm{n}}
\newcommand{\mesh}{\mathcal{T}_h}
\newcommand{\mcT}{\mathcal{T}}
\newcommand{\mcE}{\mathcal{E}}
\newcommand{\mcF}{\mathcal{F}}
\newcommand{\mcN}{\mathcal{N}}
\renewcommand{\div}{ \nabla \cdot }
\newcommand{\curl}{ \nabla \times }
\newcommand{\Omdh}{\Omega_{\mcT_{h}}}

\theoremstyle{definition}
\newtheorem{remark}{Remark}
\numberwithin{equation}{section}
\numberwithin{figure}{section}
\numberwithin{table}{section}

\begin{document}
\let\WriteBookmarks\relax
\def\floatpagepagefraction{1}
\def\textpagefraction{.001}

\shorttitle{Cut finite element methods for Maxwell's equations}    

\shortauthors{S. Myrbäck et al.}  

\title [mode = title]{Cut finite element methods for Maxwell's equations and the role of boundary condition treatment}  



%

\author[1]{Sebastian Myrbäck}

\cormark[1]


\ead{smyrback@kth.se}


\credit{Conceptualization, Methodology, Software, Investigation, Data curation, Visualization, Writing -- original draft, Writing -- review \& editing}

\affiliation[1]{organization={Department of Mathematics, KTH Royal Institute of Technology},
            addressline={Lindstedtsvägen 25}, 
            city={Stockholm},
            postcode={100 44}, 
            country={Sweden}}

\author[2]{Erik Nilsson}


\ead{erik.nilsson@umontpellier.fr}


\credit{Conceptualization, Methodology, Software, Writing -- original draft, Writing -- review \& editing}

\affiliation[2]{organization={Institut Montpelliérain Alexander Grothendieck, University of Montpellier},
            addressline={Place Eugène Bataillon},
            city={Montpellier},
            postcode={34090},
            country={France}}

\author[1]{Sara Zahedi}
\ead{sara.zahedi@math.kth.se}
\credit{Conceptualization, Methodology, Supervision, Writing -- original draft, Writing -- review \& editing}

\cortext[1]{Corresponding author}



\begin{abstract}
We develop cut finite element discretizations of the time-harmonic Maxwell equations for electromagnetic cavity problems and investigate the influence of boundary-condition treatment on eigenvalue approximations. Three formulations are considered: the wave formulation, the mixed Kikuchi formulation, and a three-field formulation based on finite element exterior calculus. For each formulation, we construct an unfitted discretization using ghost-penalty stabilization. For the three-field formulation, we introduce mixed ghost-penalty stabilization terms that preserve the underlying discrete divergence structure on unfitted meshes.

We compare the formulations using source and eigenvalue problems on fitted and unfitted meshes. For the source problems, all three formulations exhibit the expected convergence behaviour. In contrast to the wave and Kikuchi formulations, the three-field formulation provides an $H(\mathrm{div})$-conforming approximation of the magnetic flux density, whose divergence constraint is satisfied globally rather than only elementwise.  In the eigenvalue experiments, we find that the accuracy of the unfitted discretizations depends strongly on how the boundary conditions are imposed. When a boundary condition is natural, the computed eigenvalues reproduce the expected spectral clusters, and the corresponding eigenspaces are accurately approximated. In contrast, weakly imposing an essential boundary condition on the cut boundary leads to additional discrete eigenvalues and inaccurate approximations of the corresponding eigenspaces. The two boundary conditions considered have complementary roles in the formulations: a condition that is essential in the wave and Kikuchi formulations is natural in the three-field formulation, or vice versa. Consequently, for either boundary condition, one can choose a formulation in which the condition is natural. 
\end{abstract}




\maketitle

\section{Introduction}\label{sec:introduction}
Electromagnetic cavity resonators are important components in a wide range of devices used in modern physics and electrical engineering. Examples include particle accelerators \cite{padamsee2001accelerators}, hybrid quantum systems \cite{ruether2021hybridquantum,trif2012quantumcomputing}, 5G antennas \cite{goudarzi2020antennas}, photonic devices \cite{deotare2009lasers}, and axion searches \cite{stern2019particleaccel}.
They are typically described by an enclosed volume free of charge and source current, wherein the electromagnetic fields are excited by a probe or incident wave at the boundary of the volume.
The design of cavity resonators can be aided by numerical simulations. Of particular interest are the resonant frequencies of the cavity, given by the eigenvalues of the differential operator associated with the time-harmonic Maxwell's equations posed in the cavity.

Finite element methods for Maxwell's equations are well established. In particular, edge-based methods using Nédélec elements provide conforming approximations of the $H(\mathrm{curl})$ space and are widely used for electromagnetic problems; see, e.g., the reviews \cite{boffi1999computationalEM,hiptmair2002electromagFEM}. An alternative is the mixed formulation of Kikuchi \cite{kikuchi1987mixed}, in which the divergence constraint is enforced through a Lagrange multiplier. Finite element exterior calculus provides a framework for formulations in which the magnetic flux density is approximated in an $H(\mathrm{div})$-conforming space \cite{ArnFEEC18}.
In a recent contribution, Nitsche's method for weakly imposing Dirichlet boundary conditions is proposed and analyzed in a fitted FEM setting \cite{BoffiCodinaTurk2026}.

For complex geometries, it may be advantageous to avoid requiring the mesh to conform to the boundary. Cut finite element methods (CutFEM) \cite{acta2025} provide an attractive alternative to body-fitted discretizations, as the geometry can be represented independently of the background mesh. CutFEM discretizations of time-harmonic Maxwell problems have recently been considered using componentwise nodal finite elements based on a mixed interior-penalty formulation~\cite{yang2022maxwellcutfem}.  In the present work, we instead consider Nédélec and Raviart--Thomas finite element spaces and develop unfitted discretizations of three different Maxwell formulations. In contrast to componentwise nodal approximations, these spaces allow us to retain the divergence structure of Maxwell's equations at the discrete level. Beyond this aspect, we investigate how the treatment of boundary conditions influences the computed eigenvalue spectra and the approximation of the corresponding eigenspaces.

We consider the time-harmonic Maxwell's equations in a bounded domain $\Omega\subset\RR^3$ with Lipschitz boundary $\partial\Omega$, using the magnetic flux density $\bfu$ as the primary physical variable in all three formulations, for both source and eigenvalue problems. A feature that is relevant to both problems is that the same physical boundary condition can be either essential or natural depending on the formulation and the choice of auxiliary variables. For the magnetic flux density $\bfu$, for example, the condition $\bfn\times \bfu=0$ is essential in the wave and Kikuchi formulations but natural in the three-field formulation. Conversely, the condition $\bfn\times\nabla\times \bfu=\bm{g}$ is natural in the wave and Kikuchi formulations and essential in the three-field formulation. On an unfitted mesh, essential boundary conditions are enforced weakly using Nitsche's method (see e.g.~\cite{BoffiCodinaTurk2026} for a recent analysis of Nitsche's method for Maxwell's equations in a fitted setting), whereas natural boundary conditions enter directly through the variational formulation.

For the eigenvalue problem, this raises the question of whether the choice of formulation and, consequently, the way in which the physical boundary condition is imposed, affects the quality of the computed spectrum. We compare the wave formulation, the mixed Kikuchi formulation \cite{kikuchi1987mixed}, and a three-field formulation based on finite element exterior calculus \cite{ArnFEEC18}. We develop cut finite element discretizations of all three formulations using ghost-penalty stabilization. For the three-field formulation, the mixed finite element spaces form part of a discrete de Rham sequence, and the associated structure is retained on cut meshes when mixed ghost-penalty stabilizations are employed.

We solve these source and eigenvalue problems numerically and compare fitted and unfitted discretizations. For the eigenvalue problems, we consider both a simply connected domain and a domain with nontrivial topology.  The numerical experiments show that all three fitted formulations recover the expected spectra. For the unfitted discretizations, however, the quality of the computed spectra depends strongly on the treatment of the boundary conditions. In particular, we observe additional eigenmodes and perturbed eigenvalue clusters when essential boundary conditions are imposed weakly on the cut boundary. Conversely, the formulations for which the considered boundary conditions are natural accurately reproduce the expected spectra. To further examine the role of weakly imposed essential boundary conditions, we compare with fitted discretizations in which the same conditions are imposed using Nitsche's method. These fitted computations recover the expected spectra, indicating that weak imposition alone does not explain the discrepancies observed for the unfitted discretizations.

The paper is organized as follows. In \Cref{sec:prelims}, we introduce the mathematical model. In \Cref{sec:method}, we introduce the unfitted finite element formulations of Maxwell's equations. In \Cref{sec:numerics}, we present numerical experiments for source and eigenvalue problems. We conclude in \Cref{sec:conclusion}.

\section{Mathematical model}\label{sec:prelims}

In this section, we first present the strong form of the equations to be discretized.

\subsection{Time-harmonic Maxwell equations}
Let $\Omega\subset \RR^3$ be a bounded domain with Lipschitz boundary $\partial\Omega$, occupied by a linear, isotropic material. The electric field $\bfomeg$, electric displacement $\bm d$, magnetic field $\bm h$, and magnetic flux density $\bfu$ are related by
\begin{align}
 \bm{d} = \varepsilon \bfomeg,\label{eq:constitutive}\qquad
 \bfu = \mu \bm{h}.
\end{align}
Throughout this work, the permittivity $\varepsilon>0$ and permeability $\mu>0$ are globally constant scalars. We further assume that the electromagnetic fields are time-harmonic with angular frequency $k$, using the convention $e^{ikt}$.

Take any two-dimensional submanifold $\Sigma\subset\Omega$. Then the Faraday and Ampère-Maxwell laws are \cite{griffiths2023emdynamics}:
\begin{align}
 \oint_{\partial\Sigma} \bfomeg \cdot d\bm{l} &=  -\frac{d}{dt}\int_\Sigma \bfu \cdot d\bm{S}\\
    &= -ik\int_\Sigma \bfu \cdot d\bm{S},\label{eq:Faraday} \\
 \oint_{\partial\Sigma} \bm{h} \cdot d\bm{l} &= \frac{d}{dt}\int_\Sigma \bm{d} \cdot d\bm{S} + \int_\Sigma \bm{j} \cdot d\bm{S} \\
    &= ik\int_\Sigma \bm{d} \cdot d\bm{S} + \int_\Sigma \bm{j} \cdot d\bm{S},\label{eq:Ampere}
\end{align}
where $\bm{j}$ is a source current.
These give the integral form of the time-harmonic Maxwell equations \cite{hiptmair2002electromagFEM}.
After factoring out $e^{ikt}$, we regard $\bfomeg,\bm{h},\bfu,\bm{d}:\Omega\to \mathbb{C}^3$ as complex-valued functions of space, or phasors. By Stokes' theorem, the corresponding differential form is
\begin{align}
 \curl\bfomeg &= -ik\bfu, \quad\quad
 \curl\bm{h} = ik\bm{d} + \bm{j}\label{eq:compute-mag}\\
    &\text{or, using \eqref{eq:constitutive}}: \nonumber\\
 \curl\bfomeg &= -ik\bfu, \quad\quad
 \curl(\mu^{-1}\bfu) = ik\veps\bfomeg + \bm{j}. \label{eqs:maxwell}
\end{align}
Taking the divergence of the first equation in \eqref{eqs:maxwell} gives the divergence constraint (Gauss' law for magnetism)
\begin{align}
\div\bfu=0.\label{eq:div-u}
\end{align}
Taking the divergence of the second equation in \eqref{eqs:maxwell} also gives
\begin{align}
ik\div(\veps\bfomeg) = -\div\bm{j}. \label{eq:diveps}
\end{align}

\begin{remark}[Gauss' law in a resonant cavity]
For steady currents in magnetostatics, $\div\bm{j}=0$, whereas in general $\div\bm{j}\neq0$. In a source-free resonant cavity, $\bm{j}=0$, and hence, since $\varepsilon$ is constant, equation \eqref{eq:diveps} gives $\div \bfomeg=0$.
The corresponding nonzero solutions are cavity modes with time dependence $e^{ikt}$ \cite[Ch.~10.7]{cheng1989fieldwaveEM}.
 \hfill\qedsymbol
\end{remark}

We shall numerically study the eigenvalue problem and the source problem, stated below. The boundary conditions are chosen so that all three formulations considered in this work enforce the same physical condition; this choice, and its consequences for the discretizations, are discussed in \Cref{sec:bcs}.
The formulations of the eigenvalue and source problems below are obtained by taking the curl of the second equation in \eqref{eqs:maxwell}  and substituting the first equation for $\curl\bfomeg$. For the eigenvalue problem, we set $\bm{j}=0$.

\begin{enumerate}
    \item \textit{Eigenvalue problem:}
    We seek an eigenvalue $k^2 \in \RR^+$ and an eigenfunction $\bm{0}\neq\bfu:\Omega\rightarrow \CC^3$ such that
 \begin{subequations}\label{eqs:maxwell_e_eigprob}
 \begin{alignat}{2}
 \vepsi\mui \curl \curl \bfu  &= k^2 \bfu,\qquad&&\text{in }\Omega,\label{eq:eig-prob}\\
 \div \bfu &= 0,\qquad&&\text{in }\Omega, \label{eq:e_divcond_eig} \\
 \bfn\times \bfu &= \bm{0},\qquad&&\text{on }\partial\Omega. \label{eq:PMC}
 \end{alignat}
\end{subequations}

\item \textit{Source problem:} Let $\bm{j}\neq 0$. Given $k^2\in\mathbb{R}^+$ that is not an eigenvalue of \eqref{eqs:maxwell_e_eigprob}, we seek $\bfu:\Omega\rightarrow \CC^3$ such that
 \begin{subequations}\label{eqs:maxwell_e_wave_equation}
 \begin{alignat}{2}
 \vepsi\mui \curl \curl \bfu - k^2 \bfu &=
 \vepsi\curl\bm{j},\qquad&&\text{in }\Omega,\label{eq:e-wave-1}\\
 \div \bfu &= 0,\qquad&&\text{in }\Omega, \label{eq:e_divcond} \\
 \bfn\times (\curl \bfu) &= \bm{g},\qquad&&\text{on }\partial\Omega, \label{eq:PEC}
 \end{alignat}
 \end{subequations}
 where $\bm{g}\in L^2(\partial\Omega)^3$ is prescribed tangential data and $\bm{j}\in H^{\crl}(\Omega)$. For the three-field formulation, we also prescribe the normal trace $g_n:=\bfu\cdot\bfn\in L^2(\partial\Omega)$, with the compatibility condition $\int_{\partial\Omega}g_n\dif s=0$.

\end{enumerate}

\subsection{Sobolev spaces}
Denote the $L^2$-norm of a function $u$ by $\|u\|_\Omega$, and of a vector field $\bfu$ by $\|\bfu\|_\Omega$. Bold symbols are used for vector fields. We work with the following Sobolev spaces and norms:
\begin{align}
 H^1(\Omega) &:= \{ u\in L^2(\Omega) : \nabla u\in L^2(\Omega)^3 \},  &\|u\|^2_{H^1(\Omega)} := \|u\|^2_\Omega + \|\nabla u\|^2_\Omega, \\
 H^{\crl}(\Omega) &:= \{ \bfomeg\in L^2(\Omega)^3 : \curl \bfomeg\in L^2(\Omega)^3 \},  &\|\bfomeg\|^2_{H^{\crl}(\Omega)} := \|\bfomeg\|^2_\Omega + \|\curl \bfomeg\|^2_\Omega, \\
 H^{\dive}(\Omega) &:= \{ \bfu\in L^2(\Omega)^3 : \div \bfu\in L^2(\Omega) \},  &\|\bfu\|^2_{H^{\dive}(\Omega)} := \|\bfu\|^2_\Omega + \|\div \bfu\|^2_\Omega.
\end{align}
We also consider these spaces with boundary conditions:
\begin{align}
 H^1_g(\Omega) &:= \{ u\in H^1(\Omega) : u|_{\partial\Omega} = g\}, \\
 H_{\bm{g}}^{\crl}(\Omega) &:= \{\bfomeg\in H^{\crl}(\Omega) : \bfn\times\bfomeg|_{\partial\Omega}=\bm{g}\}, \\
 H^{\dive}_{g_n}(\Omega) &:= \{ \bfu\in H^{\dive}(\Omega) : \bfu\cdot\bfn|_{\partial\Omega} = g_n \}.
\end{align}
Here $\bm{g}$ is vector valued whereas the normal trace data $g_n$ is scalar valued, and we write $H_0^{\crl}(\Omega)$ and $H_0^{\dive}(\Omega)$ for the homogeneous cases. In general, the tangential trace of an $H^{\crl}(\Omega)$ field and the normal trace of an $H^{\dive}(\Omega)$ field belong to negative-order trace spaces. We assume throughout that the data and solutions are sufficiently regular for the traces used below to belong to $L^2(\partial\Omega)$. We also write $L^2_0(\Omega):=\{q\in L^2(\Omega) : \int_\Omega q\dif x = 0\}$ for the space of square-integrable functions with vanishing mean.

\subsection{Model problems and the choice of boundary conditions}\label{sec:bcs}

We will investigate three formulations in this paper. The first is the wave formulation, which discretizes \eqref{eq:e-wave-1} directly. The second is the Kikuchi formulation, which discretizes \eqref{eq:e-wave-1} but adds a Lagrange multiplier to weakly enforce the divergence constraint. Both of these formulations seek \(\bfu\in H^{\crl}(\Omega)\). We call the last formulation the three-field formulation, which introduces
\begin{align}
 \bfxi := \vepsi\mui\curl\bfu \in H^{\crl}(\Omega),\label{eq:xi}
\end{align}
and solves for $\bfu\in H^{\dive}(\Omega)$. The auxiliary field $\bfxi$ is proportional to the curl of the magnetic flux density. The electric field is recovered from the Ampère--Maxwell equation as
\begin{align}\label{eq:postprocess_efield}
 \bfomeg = -ik^{-1}(\bfxi-\vepsi\bm{j}).
\end{align}

For each problem, we impose the same physical boundary condition in all three formulations.
For the eigenvalue problem we use the perfect magnetic conductor (PMC) condition $\bfn\times\bfu=\bm{0}$ unless stated otherwise, so the eigenfunction $\bfu$ represents
the magnetic flux density. For the source problem, we use the tangential condition $\bfn\times\curl\bfu=\bm{g}$, which is the perfect electric conductor (PEC) condition when $\bm{g}=\bm{0}$.

The type of a boundary condition depends on the formulation and on the choice of auxiliary variables.
After integrating \eqref{eq:xi} by parts, the PMC condition is essential in the wave and Kikuchi formulations but natural in the three-field formulation. Conversely, if \eqref{eq:xi} holds up to the boundary, then
\begin{align}\label{eq:3f_PEC_equiv}
 \bfn\times\curl\bfu=\bm{g} \iff \bfn\times\bfxi=\vepsi\mui\bm{g},
\end{align}
making the condition essential in the three-field formulation for the $H^{\crl}(\Omega)$ variable $\bfxi$, and natural in the wave and Kikuchi formulations. Thus, although the physical boundary condition is the same, its treatment in the variational formulation differs between the three formulations. This is summarized in \Cref{tab:bcs}. We use these two complementary boundary conditions in the eigenvalue experiments to investigate how the treatment of the physical boundary condition, either as an essential condition or as a natural condition entering through the variational formulation, affects the computed spectra on unfitted meshes.

In the wave and Kikuchi formulations, boundary conditions are imposed on the variable \(\bfu \in H^{\crl}(\Omega)\) (and, in the latter case, also on \(p\)), whereas in the three-field formulation, conditions are imposed on both boundary traces \(\bfn\times\bfxi\) for \(\bfxi\in H^{\crl}(\Omega)\) and \(\bfu\cdot\bfn\) for \(\bfu\in H^{\dive}(\Omega)\).

\begin{table}[pos=ht]
 \centering
 \begin{tabular}{lccc}
  \toprule
  Boundary condition & Wave & Kikuchi & $3$-field \\
  \midrule
  $\bfn\times\bfu=\bm{0}$ & essential & essential & natural \\
  $\bfn\times\curl\bfu=\bm{g}$ & natural & natural & essential\\
 \end{tabular}
 \caption{The physical electromagnetic boundary conditions have different types in the three formulations.}
 \label{tab:bcs}
\end{table}
On fitted meshes, essential conditions are imposed by constraining boundary degrees of freedom. On unfitted meshes, they are imposed weakly. This distinction is central to the comparison of the fitted and unfitted discretizations below.

In the fitted source formulation, prescribing $\bfu\cdot\bfn$ makes the multiplier $p$ indeterminate up to a constant because the test functions have zero normal trace. We therefore use $p\in L_0^2(\Omega)$, or impose an equivalent mean-value constraint. In the unfitted formulation, the Raviart--Thomas test functions have unrestricted normal traces. The formulation then enforces $p=0$ as a natural boundary condition, which fixes the constant; see the derivation in \Cref{sec:cutfem}. The same constant-mode issue occurs for the Kikuchi formulation under the reversed boundary condition, where the multiplier belongs to $H^1(\Omega)/\RR$; see \Cref{rem:reversed}. On an unfitted mesh, the two essential electromagnetic traces are imposed separately, with penalty parameters $\lambda_{\bfxi}$ and $\lambda_{\bfu}$.

\subsection{Weak formulations}\label{sec:weakformus}
For every method considered in this work, we present the weak formulations of both the eigenvalue problem \eqref{eqs:maxwell_e_eigprob} and the source problem \eqref{eqs:maxwell_e_wave_equation}.

\subsubsection{Wave formulation}\label{sec:wave-weak}

The first formulation is referred to as the wave formulation since it discretizes the wave equation \eqref{eqs:maxwell_e_wave_equation} directly.

\begin{enumerate}
    \item \textit{Eigenvalue problem:} Find $(k^2,\bfu)\in\RR^+\times H_0^{\crl}(\Omega)$ such that
 \begin{align}\label{eqs:e_variational_eigen}
 (\vepsi\mui \curl \bfu,\curl \bfv)_{\Omega} = k^2 (\bfu,\bfv)_{\Omega}, \qquad \forall \bfv\in H_0^{\crl}(\Omega).
 \end{align}

The zero eigenvalue has infinite multiplicity and corresponds to the infinite-dimensional kernel of the curl operator; cf.\ \cite[remarks following Eq.~(6), p.~1267]{boffi1999computationalEM}.  In the numerical experiments, we therefore report only the positive spectrum.  If $\Omega$ is simply connected and $\partial\Omega$ is connected, then
 \begin{align*}
  \{\bfu\in H_0^{\crl}(\Omega):\curl\bfu=0\}=\nabla H_0^1(\Omega),
 \end{align*}
 which is infinite dimensional.

    \item \textit{Source problem:} Find $\bfu\in H^{\crl}(\Omega)$ such that
 \begin{align}\label{eqs:e_variational}
 (\vepsi\mui \curl \bfu,\curl \bfv)_{\Omega} - k^2 (\bfu,\bfv)_{\Omega} = (\vepsi\curl\bm{j},\bfv)_{\Omega} -(\vepsi\mui\bm{g},\bfv)_{\partial\Omega}, \qquad \forall \bfv\in H^{\crl}(\Omega).
 \end{align}
\end{enumerate}

\subsubsection{Kikuchi formulation}\label{sec:kikuchi-weak}
The Kikuchi formulation enforces the divergence constraint \eqref{eq:e_divcond} weakly by introducing a Lagrange multiplier $p\in H_0^1(\Omega)$; see, for example, \cite[Sec.~11.2.1]{BofBreFor13}.
\begin{enumerate}
    \item \textit{Eigenvalue problem:} Find $(k^2,\bfu,p)\in\RR^+\times H_0^{\crl}(\Omega)\times H_0^{1}(\Omega)$ such that
 \begin{subequations}\label{eqs:kikuchi_eigprob_variational}
 \begin{alignat}{2}
 (\vepsi\mui \curl \bfu,\curl \bfv)_{\Omega} + (\nabla p,\bfv)_\Omega &= k^2 (\bfu,\bfv)_{\Omega}, \qquad &&\forall \bfv\in H_0^{\crl}(\Omega),\\
 (\bfu,\nabla q)_\Omega &= 0, \qquad &&\forall q\in H_0^{1}(\Omega).
 \end{alignat}
 \end{subequations}

    \item \textit{Source problem:} Find $(\bfu,p)\in H^{\crl}(\Omega)\times H_0^{1}(\Omega)$ such that
 \begin{subequations}\label{eqs:kikuchi_variational}
 \begin{alignat}{2}
 (\vepsi\mui \curl \bfu,\curl \bfv)_{\Omega} - k^2 (\bfu,\bfv)_{\Omega} + (\nabla p,\bfv)_\Omega &= (\vepsi\curl\bm{j},\bfv)_{\Omega}\\
        &-(\vepsi\mui\bm{g},\bfv)_{\partial\Omega}, \qquad &&\forall \bfv\in H^{\crl}(\Omega),\nonumber\\
 (\bfu,\nabla q)_\Omega &= 0, \qquad &&\forall q\in H_0^{1}(\Omega).\label{eq:kikuchi_divcond}
 \end{alignat}
 \end{subequations}
 Integration by parts of \eqref{eq:kikuchi_divcond} reveals that $\div \bfu =
 0$ in the sense of distributions.
\end{enumerate}

\subsubsection{Three-field formulation}\label{sec:3field-weak}
As pointed out in \cite[Sec. 2.1]{hiptmair2002electromagFEM}, the Faraday and Ampère laws \eqref{eq:Faraday}-\eqref{eq:Ampere} reveal that, in the language of exterior calculus, $\bfomeg$ should be viewed as a differential 1-form and $\bfu$ as a differential 2-form: $\bfomeg$ is integrated over a curve, while $\bfu$ is integrated over a surface.
We take this as a design principle for the three-field finite element formulation.

The three-field formulation is particularly relevant because the magnetic flux density $\bfu$ is approximated in an $H^{\dive}(\Omega)$-conforming space, so the divergence constraint has a globally meaningful discrete interpretation.

Recall the auxiliary variable $\bfxi=\vepsi\mui\curl\bfu$ introduced in \eqref{eq:xi}. Integrating \eqref{eq:xi} by parts and introducing a Lagrange multiplier $p\in L^2(\Omega)$ into \eqref{eq:eig-prob} (respectively, \eqref{eq:e-wave-1}) gives the following three-field variational formulations. In the eigenvalue formulation, the PMC condition is natural, and $p=0$ arises as a natural boundary condition.
For the source problem, the two essential traces, $\bfn\times\bfxi$ and $\bfu\cdot\bfn$, are built into the trial spaces through \eqref{eq:3f_PEC_equiv} and the prescribed value of $g_n$, respectively.

\begin{enumerate}
    \item \textit{Eigenvalue problem:} Find $(k^2,\bfxi,\bfu,p)\in\RR^+\times H^{\crl}(\Omega)\times H^{\dive}(\Omega)\times L^2(\Omega)$ such that
 \begin{subequations}\label{eqs:3f_variational_eigprob}
 \begin{alignat}{2}
 -(\veps\mu\ \bfxi,\bftau)_{\Omega} + (\bfu,\nabla\times \bftau)_{\Omega} &= 0,
 \qquad &&\forall \bftau\in H^{\crl}(\Omega),\\
 (\nabla\times\bfxi,\bfv)_{\Omega} - (p, \nabla\cdot\bfv)_{\Omega} &= k^2( \bfu,\bfv)_{\Omega}, \qquad &&\forall \bfv\in H^{\dive}(\Omega),\\
 -(\nabla\cdot\bfu,q)_{\Omega} &= 0, \qquad &&\forall q\in L^2(\Omega).
 \end{alignat}
 \end{subequations}

    \item \textit{Source problem:} Find $(\bfxi,\bfu,p)\in H_{(\veps\mu)^{-1}\bm{g}}^{\crl}(\Omega)\times H_{g_n}^{\dive}(\Omega)\times L_0^2(\Omega)$ such that
 \begin{subequations}\label{eqs:3f_variational}
 \begin{alignat}{2}
 (\veps\mu\ \bfxi,\bftau)_{\Omega} - (\bfu,\nabla\times \bftau)_{\Omega} &= 0,
 \qquad &&\forall \bftau\in H_0^{\crl}(\Omega),\\
 (\nabla\times\bfxi,\bfv)_{\Omega}- k^2( \bfu,\bfv)_{\Omega} - (p, \nabla\cdot\bfv)_{\Omega} &= (\vepsi\curl\bm{j},\bfv)_{\Omega}, \qquad &&\forall \bfv\in H_0^{\dive}(\Omega),\label{eq:momentum}\\
 (\nabla\cdot\bfu,q)_{\Omega} &= 0, \qquad &&\forall q\in L_0^2(\Omega).
 \end{alignat}
 \end{subequations}
 Since $\bfu\cdot\bfn$ is prescribed on all of $\partial\Omega$, the test functions satisfy $\bfv\cdot\bfn|_{\partial\Omega}=0$. Consequently, $(c,\nabla\cdot\bfv)_\Omega=0$ for every constant $c$ and the multiplier $p$ is determined only up to a constant.
 This is why $p$ is sought in $L_0^2(\Omega)$.
\end{enumerate}

The first equation in \eqref{eqs:3f_variational_eigprob} and \eqref{eqs:3f_variational} is the variational form of \eqref{eq:xi}.
This formulation appears, for example, in \cite{boffi1999computationalEM}.
We derive the corresponding formulation in the unfitted case in \Cref{subsec:3field-cutfem}.

\section{Numerical methods}\label{sec:method}
We now discretize the three weak formulations. \Cref{sec:mesh} defines the mesh, \Cref{sec:fem} gives the fitted finite element methods, and \Cref{sec:cutfem} gives their cut finite element counterparts using ghost-penalty stabilizations. The three-field method uses mixed stabilization terms related to those in \cite{FraHaNilZa22}.

\subsection{Mesh}\label{sec:mesh}
Consider a bounded polyhedral domain $\Omega_0\supseteq \Omega$ in $\mathbb{R}^3$. We use a simplicial mesh of $\Omega_0$ consisting of tetrahedra $\{K_j\}_{j=1}^N$:
\begin{align}
 \mcT_{0,h} &= \{ K_j, j=1,\dots, N \}, \\
 h &= \max_{j=1,\dots,N} \diam K_j, \\
 \Omega_0 &= \bigcup_{K\in\mcT_{0,h}} K.
\end{align}
We define the active mesh $\mcT_h$ on which we define our finite element spaces as the set of elements that intersect $\Omega$:
\begin{align}
 \mcT_h &= \{ K\in\mcT_{0,h} : K\cap \Omega \neq \emptyset \}, \quad \Omdh = \bigcup_{K\in\mcT_h} K.\label{eq:active-mesh}
\end{align}
If $\Omega=\Omega_0$, then $\mcT_{0,h}=\mcT_h$.

We denote by $\mcF(K)$, $\mcE(K)$, and $\mcN(K)$ the sets of faces, edges, and nodes of $K$, respectively.
Taking unions over all elements, we obtain the sets of faces, edges, and nodes of the active mesh:
\begin{align}
 \mcF_h &=\bigcup_{K\in\mcT_h}\mcF(K), &
 \mcE_h &=\bigcup_{K\in\mcT_h}\mcE(K),  &
 \mcN_h &=\bigcup_{K\in\mcT_h}\mcN(K).
\end{align}
To each interior face $F\in\mcF_h$ we associate a fixed unit normal. On $\partial\Omega$, $\bfn$ always denotes the outward unit normal.

For the unfitted geometry, we assume that $\partial\Omega$ is sufficiently smooth and that $h$ is small relative to its reach. More precisely, $\partial\Omega\cap K$ is assumed to be either empty or a single Lipschitz surface patch for every $K\in\mcT_h$. We further assume that the boundary does not pass through mesh vertices and intersects each open mesh edge at most once. We define the set of faces associated with elements cut by the boundary by
\begin{align}
 \mcF^*_h = \{ F\in\mcF_h : F=T_1\cap T_2,\ T_1,T_2\in\mesh ,\ T_1\cap\partial\Omega \neq \emptyset\}.
\end{align}

We consider a shape-regular, quasi-uniform family of meshes. There is a constant $c_{\mathrm{sr}}>0$, independent of $h$, such that
\begin{align}
 \max_{K\in\mcT_h} \frac{h_K}{\rho_K} \leq c_{\mathrm{sr}},
\end{align}
where $h_K$ is the diameter of $K$ and $\rho_K$ is the radius of the largest ball contained in $K$. Moreover, there is a constant $c_{\mathrm{qu}}>0$, independent of $h$, such that
\begin{align}
h\leq c_{\mathrm{qu}}h_K
\qquad\text{for all }K\in\mcT_h.
\end{align}

\subsection{Standard finite element methods}\label{sec:fem}
We first consider the fitted case, $\Omega=\Omega_0$, so that the mesh conforms to the boundary $\partial\Omega$. This provides a conforming finite element baseline for the corresponding cut finite element methods introduced in \Cref{sec:cutfem}. We choose conforming finite element subspaces of the Sobolev spaces appearing in the three formulations \eqref{eqs:e_variational}, \eqref{eqs:kikuchi_variational}, and \eqref{eqs:3f_variational}. We consider only the lowest-order polynomial spaces, although each method can be extended to higher-order spaces.

Let
\[
P_h\subset H^1(\Omega),\qquad
\Nedh\subset H^{\crl}(\Omega),\qquad
\RTh\subset H^{\dive}(\Omega),\qquad
Q_h\subset L^2(\Omega)
\]
denote the first-order Lagrange space, the lowest-order Nédélec space of the first kind, the lowest-order Raviart--Thomas space, and the space of piecewise constants, respectively.

For suitable finite element representations $\bm{g}_h$ and $g_{n,h}$ of the prescribed boundary data, define
\begin{align}
   \Nedh^{\bm{g}} &:= \{\bftau_h\in\Nedh : \bfn\times \bftau_h = \bm{g}_h \text{ on }\partial\Omega\}, \\
   \RTh^{g_n} &:= \{\bfv_h\in\RTh : \bfv_h\cdot\bfn = g_{n,h} \text{ on }\partial\Omega\}.
\end{align}
Thus, $\Nedh^{\bm{g}}$ and $\RTh^{g_n}$ denote the Nédélec and Raviart--Thomas spaces with the tangential and normal traces strongly imposed, respectively.  For the lowest-order Raviart--Thomas space, strongly imposing the normal trace amounts to prescribing the normal flux on each boundary face. We also define
$P_h^0:=P_h\cap H_0^1(\Omega)$ and $Q_h^0:=Q_h\cap L_0^2(\Omega)$.
The finite element spaces form the discrete sequence
\begin{align}
P_h
\xrightarrow{\nabla}
\Nedh
\xrightarrow{\curl}
\RTh
\xrightarrow{\div}
Q_h,
\end{align}
meaning that
\begin{align}
\nabla P_h \subset \Nedh, \quad \curl \Nedh \subset \RTh, \quad \div \RTh \subset Q_h.
\end{align}

For scalar fields $p,q$ and vector fields $\bfu,\bfv$, we introduce the following bilinear forms:
\begin{align}
 m(\bfu,\bfv) &:= (\bfu,\bfv)_\Omega, \\
 a(\bfu,\bfv) &:= (\curl \bfu, \curl \bfv)_\Omega, \\
 d(p,\bfv) &:= (\nabla p, \bfv)_\Omega, \\
 c(\bfu,\bfv) &:= (\curl \bfu, \bfv)_\Omega, \\
 b(\bfu,q) &:= (\div \bfu,q)_\Omega.
\end{align}
We also introduce the linear forms:
\begin{align}
 G(\bfv) &:= (\bm{g}, \bfv)_{\partial\Omega}, \\
 J(\bfv) &:= (\curl\bm{j},\bfv)_\Omega.
\end{align}
These forms are used below to write the fitted and unfitted discrete formulations in a common notation.

\subsubsection{Wave formulation}

We now present the fitted finite element discretizations of the eigenvalue and source problems based on the weak formulations in \Cref{sec:wave-weak}.

\begin{enumerate}
   \item \textit{Eigenvalue problem:} Find $(k^2,\bfu_h)\in\RR^+\times \Nedh^0$ such that
   \begin{align}\label{eqs:wave_eigen_fem}
   a(\vepsi\mui \bfu_h,\bfv_h) = k^2 m(\bfu_h,\bfv_h), \qquad \forall \bfv_h\in \Nedh^0.
   \end{align}
   The resulting linear algebra problem is a generalized eigenvalue problem of the form $\bm{A}\vec{\bfu} = k^2\bm{M}\vec{\bfu}$, where $\vec{\bfu}$ contains the degrees-of-freedom coefficients of $\bfu_h$, and $\bm{A}$ and $\bm{M}$ are the stiffness and mass matrices. We compute its eigenpairs with a shift-and-invert Krylov method implemented in SLEPc \cite{hernandez2006slepc}. The other two formulations lead to analogous generalized eigenvalue problems with different block matrices.

   \item \textit{Source problem:} Find $\bfu_h\in \Nedh$ such that
   \begin{align}\label{eqs:wave_source_fem}
   a(\vepsi\mui \bfu_h,\bfv_h) - k^2 m(\bfu_h,\bfv_h) = J(\vepsi\bfv_h) - G(\vepsi\mui\bfv_h), \qquad \forall \bfv_h\in \Nedh.
   \end{align}
\end{enumerate}

\subsubsection{Kikuchi formulation}
We now present the fitted finite element discretizations of the eigenvalue and source problems based on the weak formulations in \Cref{sec:kikuchi-weak}.

\begin{enumerate}
    \item \textit{Eigenvalue problem:} Find $(k^2,\bfu_h, p_h)\in\RR^+\times \Nedh^0\times P_h^0$ such that
 \begin{subequations}\label{eqs:kikuchi_eigen_fem}
 \begin{alignat}{2}
 a(\vepsi\mui \bfu_h,\bfv_h) + d(p_h,\bfv_h) &= k^2 m(\bfu_h,\bfv_h), \qquad &&\forall \bfv_h\in \Nedh^0,\\
 d(q_h,\bfu_h) &= 0, \qquad &&\forall q_h\in P_h^0.
 \end{alignat}
 \end{subequations}
 The condition $p|_{\partial\Omega}=0$ is imposed strongly through $P_h^0$. The generalized eigenvalue problem takes the form
    \[\begin{bmatrix} \bm{A} & \bm{D}^T \\ \bm{D} & \bm{0} \end{bmatrix} \begin{bmatrix} \vec{\bfu} \\ \vec{p} \end{bmatrix} = k^2 \begin{bmatrix} \bm{M} & \bm{0} \\ \bm{0} & \bm{0} \end{bmatrix} \begin{bmatrix} \vec{\bfu} \\ \vec{p} \end{bmatrix},\]
 where $\bm{D}$ is the matrix corresponding to $d$.

    \item \textit{Source problem:} Find $(\bfu_h, p_h)\in \Nedh\times P_h^0$ such that
 \begin{subequations}\label{eqs:kikuchi_source_fem}
 \begin{alignat}{2}
 a(\vepsi\mui \bfu_h,\bfv_h) - k^2 m(\bfu_h,\bfv_h) + d(p_h,\bfv_h) &= J(\vepsi\bfv_h) - G(\vepsi\mui\bfv_h), \qquad &&\forall \bfv_h\in \Nedh,\\
 d(q_h,\bfu_h) &= 0, \qquad &&\forall q_h\in P_h^0.
 \end{alignat}
 \end{subequations}
\end{enumerate}

\begin{remark}[Computing the electric field from an already computed magnetic flux]\label{rem:get-magnetic}
 To compute the electric field $\bfomeg_h$ from the computed magnetic flux density $\bfu_h$ in the wave and Kikuchi formulations, we recall the second equation in \eqref{eqs:maxwell}: $\bfomeg = ik^{-1}\vepsi(\bm{j}-\mui\curl\bfu)$. We can therefore compute $\bfomeg_h$ by solving the projection problem $(\bfomeg_h, \bftau_h)_{\Omega} = (ik^{-1}\vepsi(\bm{j}-\mui\curl\bfu_h), \bftau_h)_{\Omega}$ for all $\bftau_h\in \Nedh$. It is also possible to compute a discrete electric field directly from the electric-field formulation of Maxwell's equations (sometimes called the e-formulation \cite{hiptmair2002electromagFEM}).
 \hfill\qedsymbol
\end{remark}

\subsubsection{Three-field formulation}

We now present the three-field fitted finite element discretizations of the eigenvalue and source problems based on the weak formulations in \Cref{sec:3field-weak}.

\begin{enumerate}
    \item \textit{Eigenvalue problem:} Find $(k^2,\bfxi_h,\bfu_h,p_h)\in\RR^+\times \Nedh\times \RTh\times Q_h$ such that
 \begin{subequations}\label{eqs:3field_eigen_fem}
 \begin{alignat}{2}
 -m(\veps\mu\ \bfxi_h,\bftau_h) + c(\bftau_h, \bfu_h) &= 0, \qquad &&\forall \bftau_h\in \Nedh,\\
 c(\bfxi_h,\bfv_h) - b(\bfv_h,p_h) &= k^2 m(\bfu_h,\bfv_h), \qquad &&\forall \bfv_h\in \RTh,\\
 -b(\bfu_h,q_h) &= 0, \qquad &&\forall q_h\in Q_h.
 \end{alignat}
 \end{subequations}
 The generalized eigenvalue problem takes the form
    \[\begin{bmatrix} -\bm{M}_{\veps\mu} & \bm{C}^T & \bm{0} \\ \bm{C} & \bm{0} & -\bm{B}^T \\ \bm{0} & -\bm{B} & \bm{0} \end{bmatrix} \begin{bmatrix} \vec{\bfxi} \\ \vec{\bfu} \\ \vec{p} \end{bmatrix} = k^2 \begin{bmatrix} \bm{0} & \bm{0} & \bm{0} \\ \bm{0} & \bm{M} & \bm{0} \\ \bm{0} & \bm{0} & \bm{0} \end{bmatrix} \begin{bmatrix} \vec{\bfxi} \\ \vec{\bfu} \\ \vec{p} \end{bmatrix}.\]

    \item \textit{Source problem:} Find $(\bfxi_h,\bfu_h,p_h)\in \Nedh^{(\veps\mu)^{-1}\bm{g}}\times \RTh^{g_n}\times Q_h^0$ such that
 \begin{subequations}\label{eqs:3field_source_fem}
 \begin{alignat}{2}
 -m(\veps\mu\ \bfxi_h,\bftau_h) + c(\bftau_h, \bfu_h) &= 0,
 \qquad &&\forall \bftau_h\in \Nedh^0,\\
 c(\bfxi_h,\bfv_h)- k^2 m(\bfu_h,\bfv_h) - b(\bfv_h,p_h) &= J(\vepsi\bfv_h), \qquad &&\forall \bfv_h\in \RTh^0,\\
 -b(\bfu_h,q_h) &= 0, \qquad &&\forall q_h\in Q_h^0.
 \end{alignat}
 \end{subequations}
 Both members of the essential pair are imposed strongly here, the tangential trace by constraining the edge degrees of freedom of $\Nedh$ and the normal trace by prescribing the boundary flux moments of $\RTh$. In practice, we use $Q_h$ and a scalar Lagrange multiplier to prescribe $(p_h,1)_\Omega=m_p$. We take $m_p=0$, except in the manufactured experiment in \Cref{sec:sphere}.
\end{enumerate}

The electric field $\bfomeg_h$ is recovered from $\bfxi_h$ by the algebraic relation \eqref{eq:postprocess_efield}; this requires no additional global solve.

\subsection{Cut finite element methods}\label{sec:cutfem}
We now consider meshes that are unfitted to $\partial\Omega$. The finite element spaces introduced in \Cref{sec:fem} are restricted to the active mesh $\mcT_h$ defined in \eqref{eq:active-mesh}; for simplicity, we use the same notation for the restricted spaces. For example, $\Nedh$ now denotes $\Nedh|_{\mathcal{T}_h}$. Essential boundary conditions are imposed weakly using Nitsche or penalty terms, while natural boundary conditions enter through the variational formulation.

Let $u,v:\Omega\to \RR^\ell$, $\ell=1,3$. For a facet $F\in\mcF^*_h$ with $F=T_1\cap T_2$, where $T_1,T_2\in\mcT_h$, define the facet patch $M_F=T_1\cup T_2$. On $M_F$ we can define the patch jump \cite{preuss2018} of a discrete function $u$ as
\begin{align}
 [u] = u_{1}-u_{2},
\end{align}
where $u_{i}=u|_{T_i}$ on $T_i$ and is extended canonically on $T_j$, $j\neq i$, so that the polynomial $u|_{T_i}$ can be evaluated on $T_j$. (For a discrete vector field $\bfu:\Omega\to \RR^3$, the jump $[\bfu]$ is defined componentwise.) We then define the ghost-penalty stabilization
\begin{align}
 s_\eta(u,v) &= \sum_{F\in\mcF^*_h} \int_{M_F} \eta [u]\cdot[v],
    \label{eq:stab}
\end{align}
where $\eta>0$ is a stabilization parameter.

Ghost-penalty stabilization terms control the finite element functions across the active mesh and ensure uniform stability independently of how the physical boundary intersects the background mesh.
In particular, they prevent the conditioning of the system matrices from deteriorating as the position of $\partial\Omega$ varies relative to the background mesh.

Define the stabilized bilinear forms:
\begin{align}
 M(\bfu,\bfv) &:= m(\bfu,\bfv) + s_{\eta_M}(\bfu,\bfv), \\
 A(\bfu,\bfv) &:= a(\bfu,\bfv) + s_{\eta_A}(\curl \bfu,\curl \bfv), \\
 C(\bfu,\bfv) &:= c(\bfu,\bfv) + s_{\eta_C}(\curl \bfu,\bfv), \\
 B(\bfu,q) &:= b(\bfu,q) + s_{\eta_B}(\div \bfu,q).
\end{align}
We use $\eta_\bullet$ to denote the coefficient in front of each patch term. These coefficients are distinct from the boundary penalty parameters $\lambda_\bullet$ introduced below.

For a positive penalty parameter $\lambda$, and for scalar- or vector-valued traces $w,z$, let
\begin{align}
 e_\lambda(w,z) &:= (\lambda h^{-1}w,z)_{\partial\Omega}.
\end{align}
We also introduce the boundary forms arising from integration by parts:
\begin{align}
 c_\partial(\bfu,\bfv) &:= (\bfn\times \bfu,\bfv)_{\partial\Omega}, \label{eq:cbnd}\\
 b_\partial(\bfu,q) &:= (\bfu\cdot\bfn,q)_{\partial\Omega}. \label{eq:bbnd}
\end{align}
As summarized in \Cref{tab:bcs}, the PMC condition $\bfn\times\bfu=\bm{0}$ is essential in the Wave and Kikuchi formulations and natural in the three-field formulation. For the Wave and Kikuchi formulations, this tangential boundary condition is therefore imposed weakly on the unfitted mesh. We use the symmetric Nitsche formulation:
\begin{align}
 \mathcal A_{\lambda_{\mathrm t}}(\bfu,\bfv)
 &:={}
 A(\vepsi\mui\bfu,\bfv)
 -(\vepsi\mui\curl\bfu,\bfn\times\bfv)_{\partial\Omega}
 -(\bfn\times\bfu,\vepsi\mui\curl\bfv)_{\partial\Omega}\nonumber\\
 &\phantom{{}:={}}+e_{\lambda_{\mathrm t}}(\bfn\times\bfu,\bfn\times\bfv).
 \label{eq:cutfem_tangential_nitsche}
\end{align}
Here $\lambda_{\mathrm t}>0$ is the penalty parameter associated with the tangential boundary condition.

In the three-field formulation, the PMC condition ($\bfn\times\bfu=\bm{0}$) does not require a Nitsche term. For the source problem, the corresponding tangential trace condition on $\bfxi$ is essential and is imposed weakly.

\subsubsection{Wave formulation}

\begin{enumerate}
    \item \textit{Eigenvalue problem:} Find $(k^2,\bfu_h)\in\RR^+\times \Nedh$ such that
 \begin{align}\label{eqs:wave_eigen_cutfem}
 \mathcal A_{\lambda_{\mathrm t}}(\bfu_h,\bfv_h)
 = k^2 M(\bfu_h,\bfv_h),
 \qquad \forall \bfv_h\in \Nedh.
 \end{align}
 Here the homogeneous PMC condition is imposed weakly through the tangential Nitsche form \eqref{eq:cutfem_tangential_nitsche}.

    \item \textit{Source problem:} Find $\bfu_h\in \Nedh$ such that
 \begin{align}\label{eqs:wave_source_cutfem}
 A(\vepsi\mui \bfu_h,\bfv_h) - k^2 M(\bfu_h,\bfv_h) = J(\vepsi\bfv_h) - G(\vepsi\mui\bfv_h), \qquad \forall \bfv_h\in \Nedh.
 \end{align}
\end{enumerate}

\subsubsection{Kikuchi formulation}

\begin{enumerate}
    \item \textit{Eigenvalue problem:} Find $(k^2,\bfu_h, p_h)\in\RR^+\times \Nedh\times P_h$ such that
 \begin{subequations}\label{eqs:kikuchi_eigen_cutfem}
 \begin{alignat}{2}
 \mathcal A_{\lambda_{\mathrm t}}(\bfu_h,\bfv_h)+d(p_h,\bfv_h)-b_{\partial}(\bfv_h,p_h)
 &= k^2 M(\bfu_h,\bfv_h), \qquad &&\forall \bfv_h\in \Nedh,\\
 d(q_h,\bfu_h)-b_{\partial}(\bfu_h,q_h)-e_{\lambda_p}(p_h,q_h)+s_{\eta_p}(\nabla p_h, \nabla q_h)
 &= 0, \qquad &&\forall q_h\in P_h.
 \end{alignat}
 \end{subequations}

    \item \textit{Source problem:} Find $(\bfu_h, p_h)\in \Nedh\times P_h$ such that
 \begin{subequations}\label{eqs:kikuchi_source_cutfem}
 \begin{alignat}{2}
 A(\vepsi\mui \bfu_h,\bfv_h)-k^2M(\bfu_h,\bfv_h)+d(p_h,\bfv_h)-b_{\partial}(\bfv_h,p_h)
 &= J(\vepsi\bfv_h)-G(\vepsi\mui\bfv_h), \qquad &&\forall \bfv_h\in \Nedh,\\
 d(q_h,\bfu_h)-b_{\partial}(\bfu_h,q_h)-e_{\lambda_p}(p_h,q_h)+s_{\eta_p}(\nabla p_h, \nabla q_h)
 &= 0, \qquad &&\forall q_h\in P_h.
 \end{alignat}
 \end{subequations}
\end{enumerate}
The eigenvalue problem uses \(\mathcal A_{\lambda_{\mathrm t}}\) because the PMC condition is essential, whereas the source condition \(\bfn\times\curl\bfu=\bm g\) is natural and therefore enters through \(G\). In both Kikuchi problems the full space $P_h$ is used. In each formulation, the two $b_\partial$ terms provide the symmetric boundary terms
\(- (p_h,\bfv_h\cdot\bfn)_{\partial\Omega}\) and
\(- (\bfu_h\cdot\bfn,q_h)_{\partial\Omega}\), while
\(-e_{\lambda_p}(p_h,q_h)\) weakly imposes $p=0$.
Together, these terms
give the symmetric mixed Nitsche formulation considered in \cite{BoffiCodinaTurk2026} for fitted meshes.

\begin{remark}[Computing the electric field]
To compute an approximate electric field $\bfomeg_h$ in the unfitted wave and Kikuchi formulations, we proceed similarly to \Cref{rem:get-magnetic}, but now stabilize the projection using \eqref{eq:stab}. Fixing $\eta>0$ small, we solve
$$(\bfomeg_h, \bftau_h)_{\Omega} + s_{\eta}(\bfomeg_h, \bftau_h) = (ik^{-1}\vepsi(\bm{j}-\mui\curl\bfu_h),\bftau_h)_\Omega \qquad\forall\bftau_h\in\Nedh.$$
\hfill\qedsymbol
\end{remark}

\subsubsection{Three-field formulation}
\label{subsec:3field-cutfem}

\begin{enumerate}
    \item \textit{Eigenvalue problem:} Find $(k^2,\bfxi_h,\bfu_h,p_h)\in\RR^+\times \Nedh\times \RTh\times Q_h$ such that
 \begin{subequations}\label{eqs:3field_eigen_cutfem}
 \begin{alignat}{2}
 -M(\veps\mu\ \bfxi_h,\bftau_h) + C(\bftau_h, \bfu_h) &= 0, \qquad &&\forall \bftau_h\in \Nedh,\\
 C(\bfxi_h,\bfv_h) - B(\bfv_h,p_h) &= k^2 M(\bfu_h,\bfv_h), \qquad &&\forall \bfv_h\in \RTh,\\
 -B(\bfu_h,q_h) &= 0, \qquad &&\forall q_h\in Q_h.
 \end{alignat}
 \end{subequations}

    \item \textit{Source problem:} Find $(\bfxi_h,\bfu_h,p_h)\in \Nedh\times \RTh\times Q_h$ such that
 \begin{subequations}\label{eqs:3field_source_cutfem}
 \begin{alignat}{2}
 -M(\veps\mu\bfxi_h,\bftau_h)+C(\bftau_h,\bfu_h)-c_\partial(\bftau_h,\bfu_h)\nonumber\\
 \quad-e_{\lambda_{\bfxi}}(\bfn\times\bfxi_h,\bfn\times\bftau_h)
 &=-e_{\lambda_{\bfxi}}(\vepsi\mui\bm g,\bfn\times\bftau_h), \qquad &&\forall \bftau_h\in\Nedh,\\
 C(\bfxi_h,\bfv_h)-k^2M(\bfu_h,\bfv_h)-B(\bfv_h,p_h)-c_\partial(\bfxi_h,\bfv_h)\nonumber\\
 \quad+e_{\lambda_{\bfu}}(\bfu_h\cdot\bfn,\bfv_h\cdot\bfn)
 &=J(\vepsi\bfv_h)-G(\vepsi\mui\bfv_h)\nonumber\\
 &\quad+e_{\lambda_{\bfu}}(g_n,\bfv_h\cdot\bfn), \qquad &&\forall \bfv_h\in\RTh,\\
 -B(\bfu_h,q_h)&=0, \qquad &&\forall q_h\in Q_h.\label{eq:cutfem-div}
 \end{alignat}
 \end{subequations}

In the unfitted three-field formulation, the essential boundary conditions
\[
\bfn\times\bfxi=\vepsi\mui \bm g,
\qquad
\bfu\cdot\bfn=g_n
\qquad\text{on }\partial\Omega
\]
are imposed weakly.
On an unfitted mesh, the test function $\bftau$ has no vanishing tangential trace. Using
 \begin{align}\label{eq:ibp_curl}
   (\curl\bfu,\bftau)_{\Omega}
   = (\bfu,\curl\bftau)_{\Omega}
     +(\bfn\times\bfu,\bftau)_{\partial\Omega},
 \end{align}
 the relation $\veps\mu\bfxi=\curl\bfu$ from \eqref{eq:xi} integrated by parts becomes
 \begin{align}\label{eq:step1}
   (\veps\mu\bfxi,\bftau)_{\Omega}
   -(\bfu,\curl\bftau)_{\Omega}
   +(\bfu,\bfn\times\bftau)_{\partial\Omega}=0.
 \end{align}
To impose the essential tangential condition $\bfn\times\bfxi=\vepsi\mui \bm g$ weakly, we add the Nitsche consistency terms
\begin{align*}
 -(\bfn\times\bfxi,\bfv)_{\partial\Omega}
 +(\vepsi\mui\bm{g},\bfv)_{\partial\Omega},
\end{align*}
and the penalty terms
\begin{align*}
 (\lambda_{\bfxi} h^{-1}\bfn\times\bfxi,\bfn\times\bftau)_{\partial\Omega}
 -(\lambda_{\bfxi} h^{-1}\vepsi\mui\bm{g},\bfn\times\bftau)_{\partial\Omega}.
\end{align*}

The second equation is
 \begin{align*}
  \curl\bfxi-k^2\bfu+\nabla p=\vepsi\curl\bm j,
 \end{align*}
 and testing with $\bfv$ and integrating by parts gives
 \begin{equation}\label{eq:step2}
 \begin{aligned}
  &(\curl\bfxi,\bfv)_\Omega-k^2(\bfu,\bfv)_\Omega
  -(p,\div\bfv)_\Omega+(p,\bfv\cdot\bfn)_{\partial\Omega}
  =(\vepsi\curl\bm j,\bfv)_\Omega.
 \end{aligned}
 \end{equation}
 In the unfitted method, $p=0$ on $\partial\Omega$ is the natural boundary condition associated with the unrestricted normal trace of $\bfv$. Hence the boundary term vanishes. To impose the boundary condition
 \(\bfu\cdot\bfn=g_n\) weakly, we add the penalty term \((\lambda_{\bfu} h^{-1}\bfu\cdot\bfn, \bfv\cdot\bfn)_{\partial\Omega}-(\lambda_{\bfu} h^{-1}g_n, \bfv\cdot\bfn)_{\partial\Omega}\) which also vanishes for the exact solution.

After adding patch stabilization to stabilize the volume integrals, we end up in \eqref{eqs:3field_source_cutfem}. The mixed stabilization terms are designed to retain the discrete compatibility properties associated with the de Rham sequence, in particular the discrete divergence constraint, also on unfitted meshes.

The weak imposition of the tangential trace introduces a symmetric term and a penalty term, whereas the normal trace is imposed by a penalty term only. Since the Raviart--Thomas test functions are not constrained to have vanishing normal trace on $\partial\Omega$, and no pressure boundary term is introduced, $p=0$ arises as a natural boundary condition. Consequently,  constants are not in the nullspace of the multiplier, and the unfitted formulation can use $Q_h$ without a separate mean-value constraint.

\end{enumerate}

\begin{remark}[Omitting the consistency term for the normal trace]\label{rem:no_consistency}
 A fully adjoint-consistent Nitsche treatment of $\bfu\cdot\bfn=g_n$ would also add $b_\partial(\bfu_h,q_h)$ to the third equation and $(g_n,q_h)_{\partial\Omega}$ to its right-hand side. This would change the discrete constraint to
 \begin{align*}
  B(\bfu_h,q_h)=b_\partial(\bfu_h,q_h)-(g_n,q_h)_{\partial\Omega}.
 \end{align*}
 We deliberately omit this pair of terms because the resulting constraint would not preserve the zero elementwise-divergence property on the cut elements.
 The normal penalty still imposes the boundary data, while the unmodified third equation retains the divergence property studied in \Cref{sec:sphere}. A related choice is discussed for incompressible flow in \cite{frachon_stokes_2024}.
 \hfill\qedsymbol
\end{remark}

\subsection{The divergence condition} \label{sec:divergence}
A divergence-free constraint appears in many physical models, including incompressible Navier--Stokes and Stokes flow. In the present problem, \eqref{eq:div-u} requires the magnetic flux density to be divergence-free. Several recent unfitted methods have been designed to preserve a pointwise divergence constraint; see, for example, \cite{LiNeOl23,BuHa24,FraHaNilZa22,frachon_stokes_2024}.

For the lowest-order Nédélec space used in the wave and Kikuchi methods,
\begin{align*}
 \div(\bfu_h|_K)=0,\qquad\text{for every }K\in\mcT_h.
\end{align*}
This is an elementwise statement. Since a Nédélec field need not have a continuous normal trace across element faces, it does not by itself imply that $\bfu_h\in H^{\dive}(\Omega)$ or that its distributional divergence vanishes.

In the three-field formulation, $\bfu_h\in\RTh\subset H^{\dive}(\Omega)$ and $\div\RTh\subset Q_h$, so the divergence constraint together with the mixed stabilization terms give a globally meaningful divergence-free flux. This can be seen by testing \eqref{eq:cutfem-div} with $q_h=\nabla\cdot\bfu_h$, resulting in
\begin{equation}
    \|\nabla\cdot\bfu_h\|_{L^2(\Omega)}^2 + s_{\eta_B}(\nabla\cdot\bfu_h,\nabla\cdot\bfu_h)=0.
\end{equation}
Together with standard CutFEM estimates, this implies that $\bfu_h$ is pointwise divergence-free on the whole active mesh domain $\Omega_{\mathcal{T}_h}$, and the same argument holds for the eigenvalue problem \eqref{eqs:3field_eigen_cutfem}. This is proven in more detail in \cite{frachon_stokes_2024,FraHaNilZa22}. In \Cref{sec:sphere}, we monitor the broken divergence of the discrete flux. For the Nédélec solutions, this quantity measures the elementwise divergence, whereas for the three-field solution, since $\bfu_h\in H^{\dive}(\Omega)$, it also represents the global divergence.

\section{Numerical experiments}\label{sec:numerics}
We consider numerical experiments for both the source and eigenvalue problems. The source problem is used to assess convergence, recovery of the electromagnetic fields, and the discrete divergence constraint, while the eigenvalue problem is used to investigate the effect of unfitted boundary treatment on the computed spectrum.

For simplicity, we set $\mu=\veps=1$. In all examples, we use $\eta_A=\eta_M=\eta_B=\eta_C=\eta_p=1$. The stabilized electric-field projection uses $\eta=0.01$. We use $\lambda_{\bfxi}=\lambda_{\bfu}=10$ for the three-field source problem and $\lambda_p=500$ for the Kikuchi method in the source problem. The eigenvalue experiments use $\lambda_{\mathrm t}=\lambda_p=\lambda_{\bfxi}=\lambda_{\bfu}=10^2$.  We study eigenvalue problems on a sphere and a spherical shell, and a source problem on a sphere.

In this work, we use a level-set function $\phi$ to represent the geometry. See \cite{levelsetDB} for examples of level-set primitives and operations for combining them.  We use the convention $\Omega=\{\phi<0\}$, so that the normal $\bfn=\frac{\nabla\phi}{|\nabla\phi|}$ on $\partial\Omega$.
(With the opposite convention $\Omega=\{\phi>0\}$, the orientation of the normal is reversed.) We approximate the boundary $\partial\Omega$ by the piecewise-linear zero level set of $\phi$. Consequently, its intersection with a cut tetrahedron is a triangle or a quadrilateral.

The code used to reproduce the data is described in the Code availability section. Claude Code (Anthropic) Sonnet 5.5 was used for debugging and assistance in coding the analysis and reproduction scripts for the eigenvalue example. 

\subsection{Eigenvalue problem}
We compute the generalized eigenvalue problems using a shift-and-invert Krylov method implemented in SLEPc \cite{hernandez2006slepc}. The shift is chosen such that the smallest positive eigenvalues are returned. In the wave formulation, the eigenvalues associated with the discrete kernel of the curl operator are omitted.
In the \emph{unfitted} Kikuchi formulation with the $\nabla p$--$\nabla q$ stabilization present, additional negative eigenvalues are observed; these are also omitted from the displayed positive spectrum.

\subsubsection{Sphere}\label{subsec:sphere}
Let $\Omega=B_R(\bm{c})$ be the sphere of radius $R=\pi/3$ centered at $\bm{c}=(\pi/2,\pi/2,\pi/2)$. The background mesh is $[0,\pi]^3$ with mesh size $h=\pi/24$.

For $\mu=\veps=1$, the eigenvalues are $k^2 = (r/R)^2$, where $r$ are roots of a spherical Bessel equation and are computed numerically and shown in the leftmost column of \Cref{tab:sphere_eigenvalues}. The first three eigenvalues have multiplicities $3$, $5$, and $3$. The eigenvalues of the finite element approximations are shown in the remaining columns.

\begin{table}[pos=ht]
    \centering
    \resizebox{\textwidth}{!}{
    \begin{tabular}{c@{\quad}cc@{\quad}cc@{\quad}cc}
        \toprule
        Reference
        & Wave (FEM) & Wave (CutFEM)
        & Kikuchi (FEM) & Kikuchi (CutFEM)
        & Three-field (FEM) & Three-field (CutFEM) \\ \midrule
        6.864649  & 6.878549  & 6.011169 & 6.878549  & 5.244128 & 6.918384  & 6.906836 \\
        6.864649  & 6.879455  & 6.028555 & 6.879455  & 5.289085 & 6.919039  & 6.934399 \\
        6.864649  & 6.880358  & 6.034277 & 6.880358  & 5.336420 & 6.919677  & 6.937921 \\
        13.658979 & 13.687286 & 6.071745 & 13.687286 & 5.750935 & 13.756773 & 13.550824 \\
        13.658979 & 13.694043 & 6.978914 & 13.694043 & 6.063101 & 13.759917 & 13.553560 \\
        13.658979 & 13.698193 & 6.981487 & 13.698193 & 6.074971 & 13.761725 & 13.640628 \\
        13.658979 & 13.702233 & 6.982195 & 13.702233 & 6.147796 & 13.763731 & 13.683654 \\
        13.658979 & 13.705076 & 6.982302 & 13.705076 & 6.190382 & 13.764325 & 13.819273 \\
        18.411737 & 18.297257 & 7.131060 & 18.297257 & 6.201380 & 18.538931 & 18.314991 \\
        18.411737 & 18.313167 & 7.190053 & 18.313167 & 6.213003 & 18.547236 & 18.526642 \\
        18.411737 & 18.325769 & 7.192063 & 18.325769 & 6.392121 & 18.552754 & 18.711710 \\
        \bottomrule
    \end{tabular}}
    \caption{Reference eigenvalues and the eleven smallest positive eigenvalues for the sphere with the PMC boundary condition at $h=\pi/24$. Near-zero modes of the wave formulation are omitted.}
    \label{tab:sphere_eigenvalues}
\end{table}

\begin{figure}
    \centering
    \includegraphics[width=1.0\textwidth]{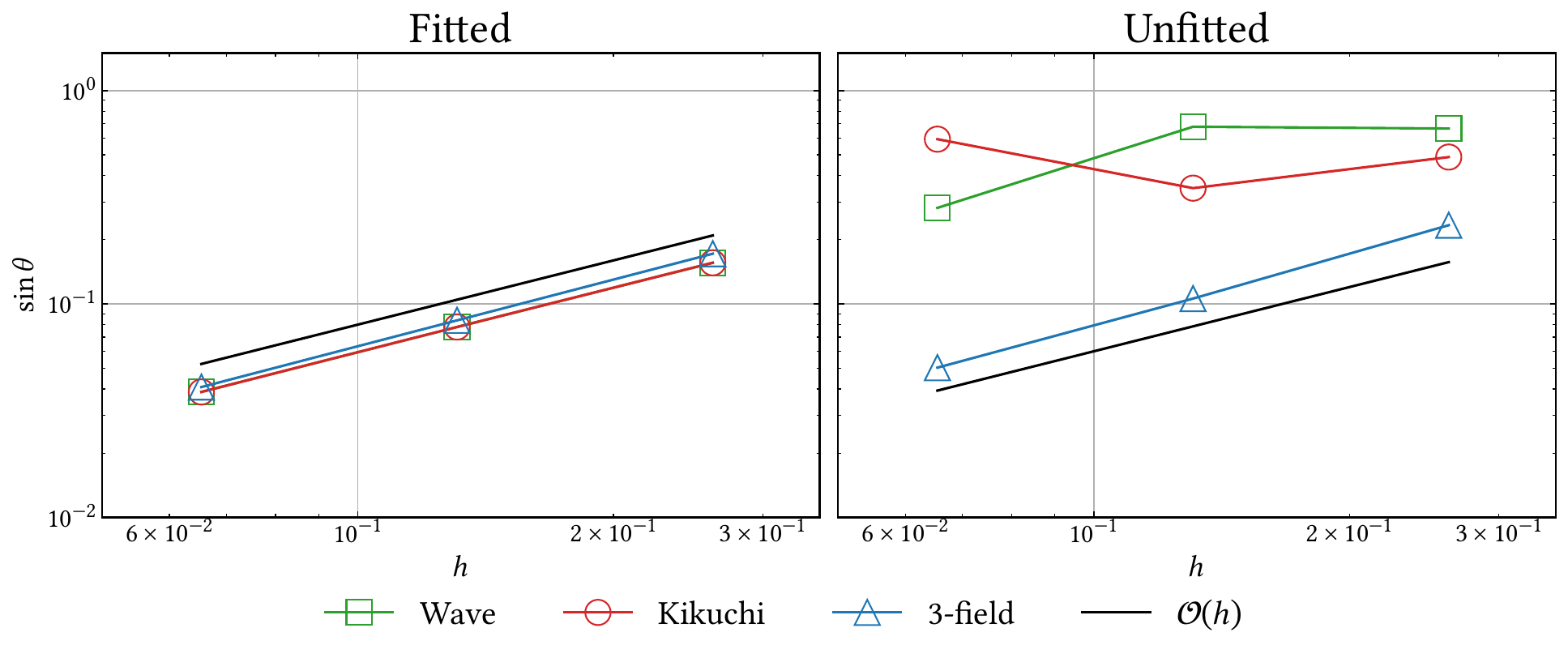}
    \caption{\Cref{subsec:sphere}: Sine of the largest principal angle in $L^2(\Omega)$ for the first exact eigenspace, $k^2=6.8646$ with multiplicity three. The three computed eigenfields with the smallest individual angles to this exact eigenspace are selected for the mesh sizes $h=\pi/12,\pi/24,\pi/48$. \textit{Left:} FEM. \textit{Right:} CutFEM.}
    \label{fig:eigenspace-sphere}
\end{figure}

As seen in \Cref{tab:sphere_eigenvalues}, the three fitted methods reproduce the exact multiplicities and yield accurate eigenvalue approximations. The fitted Wave and Kikuchi formulations have exactly the same positive discrete spectrum. This equality is algebraic: with the boundary conditions imposed strongly, the fitted spaces form the boundary-compatible discrete complex
\begin{align}
    P_h^0 \xrightarrow{\nabla} \Nedh^0 \xrightarrow{\curl} \RTh^0,
\end{align}
which is exact due to the trivial topology of the sphere.
Hence $\nabla P_h^0=\ker(\curl|_{\Nedh^0})$, and every positive Wave eigenvector can thus be seen to be $L^2$-orthogonal to the discrete gradients. This is precisely the constraint imposed by the Kikuchi multiplier. Conversely, testing the first fitted Kikuchi equation with discrete gradients gives $p_h=0$. The two formulations therefore have the same finite positive spectrum.

The unfitted three-field method also resolves the first clusters accurately. The unfitted Wave and Kikuchi methods, however, fail to accurately approximate both the eigenvalues and the multiplicities.

To measure the accuracy of the computed eigenspaces, we use the largest principal angle between the exact and computed eigenspaces in $L^2(\Omega)$. The sine of this angle, denoted by $\sin \theta$, measures the discrepancy between the two spaces: a value close to zero indicates that the computed eigenspace closely approximates the exact one. We study the eigenspace for $k^2=6.8646$, which has multiplicity three. For each mesh size, we select the three computed eigenfields with the smallest individual angles to the exact eigenspace and compute the largest principal angle between the resulting spaces; see \Cref{fig:eigenspace-sphere}.

The selection of the numerical eigenfields is based on knowing the exact solutions, which could lead to overly optimistic eigenfields in the essential boundary condition cases, where some computed eigenfields do not clearly belong to the exact eigenvalue cluster.
Even so, the essential boundary condition CutFEM eigenspaces do not converge correctly, while the fitted and natural boundary condition methods recover the intended cluster.

In \Cref{tab:sphere_robustness} we compare the same eigenspace error for the Wave CutFEM and the three-field CutFEM solutions, comparing with the best possible approximation of the exact eigenfield in the Nédélec space on the active mesh for the Wave formulation. This is computed as \begin{equation}
\delta(E,\Nedh)
=\sup_{\substack{v\in E\\ \|v\|_{L^2(\Omega)}=1}}
\inf_{w_h\in \Nedh}\|v-w_h\|_{L^2(\Omega)},
\end{equation}
where $E$ is the exact eigenspace. For the three-field method, the best approximation is computed in the active Raviart--Thomas space.
We also count the number of eigenvalues in the interval $(10^{-2},11]$, which should contain only the first eigenvalue cluster, of multiplicity three.
\begin{table}[pos=ht]
    \centering
    \begin{tabular}{lcccc}
        \toprule
        $h$ & $\pi/12$ & $\pi/24$ & $\pi/48$ & $\pi/96$ \\
        \midrule
        Wave: eigenspace error $\sin\theta$ & 0.664 & 0.677 & 0.282 & 0.246 \\
        Wave: best-approximation error $\delta(E,\Nedh)$ & 0.146 & 0.083 & 0.044 & 0.0226 \\
        $\#$ Wave eigenvalues in $(10^{-2},11]$ & 12 & 42 & 90 & 230 \\
        Three-field: eigenspace error $\sin\theta$ & 0.234 & 0.106 & 0.050 & 0.0247 \\
        Three-field: best-approximation error $\delta(E, \RTh)$ & 0.164 & 0.090 & 0.046 & 0.0235 \\
        $\#$ three-field eigenvalues in $(10^{-2},11]$ & 3 & 3 & 3 & 3 \\
        \bottomrule
    \end{tabular}
    \caption{\Cref{subsec:sphere}: Comparison between the eigenspace approximation error for the Wave and Three-field CutFEM solutions using the PMC boundary condition, best possible approximation error, and number of eigenvalues in the interval $(10^{-2},11]$.}
    \label{tab:sphere_robustness}
\end{table}

The number of eigenvalues in the interval containing the first exact eigenvalue cluster increases substantially under mesh refinement for the Wave CutFEM, whereas the three-field  CutFEM consistently produces exactly the expected three eigenvalues. Thus, the additional modes do not disappear under mesh refinement and are not merely small perturbations of the physical eigenvalues. The three-field CutFEM eigenspace error is close to its best-approximation error, whereas the Wave CutFEM eigenspace error is substantially larger. This suggests that the Wave CutFEM space has sufficient approximation capability to represent the exact eigenspace accurately, but that the computed eigenspace does not achieve this approximation quality.

To further investigate the deterioration of the computed spectrum and eigenspace approximations observed for the unfitted discretizations, we consider the Wave and Kikuchi formulations on a mesh fitted to the sphere, with the tangential condition imposed weakly using Nitsche's method. The condition $p_h|_{\partial\Omega}=0$ is imposed either weakly or strongly, see \Cref{tab:sphere_fitted_nitsche_penalty}. Both methods recover the correct spectrum and multiplicities. The Wave and Kikuchi spectra differ slightly when the pressure condition is imposed weakly but are identical when it is imposed strongly.  Thus, weak imposition of essential boundary conditions by itself is not enough to explain the discrepancy observed in the CutFEM results in \Cref{tab:sphere_eigenvalues} and \Cref{fig:eigenspace-sphere}.

\begin{table}[pos=ht]
    \centering
    \begin{tabular}{c@{\qquad}ccc}
        \toprule
        Reference & Wave (FEM) & \multicolumn{2}{c}{Kikuchi (FEM)} \\
        \cmidrule(lr){3-4}
        & & Weak $p$ & Strong $p$ \\
        \midrule
        6.864649 & 6.878462  & 6.878518  & 6.878462 \\
        13.658979 & 13.687054 & 13.687102 & 13.687054 \\
        18.411737 & 18.296989 & 18.297283 & 18.296989 \\
        \bottomrule
    \end{tabular}
    \caption{\Cref{subsec:sphere}: Smallest eigenvalue in each cluster corresponding to the reference
    eigenvalues on the fitted sphere with $h=\pi/24$.
    In all three computations, $\bfn\times\bfu_h=0$ is imposed by symmetric
    Nitsche terms. In the Kikuchi formulation, $p_h=0$ is imposed either
    weakly by a boundary penalty, with $\lambda_p=10^2$, or strongly by eliminating the scalar
    boundary degrees of freedom.}
    \label{tab:sphere_fitted_nitsche_penalty}
\end{table}

To investigate the cause, we performed several tests:
\begin{itemize}
    \item \textbf{Parameter variation:} For the Wave formulation on the sphere, we varied the Nitsche penalty from $10^2$ to $10^5$ and the curl and mass ghost-penalty parameters from $10^{-2}$ to $10^2$. The eigenspectra were affected by these parameter variations, but we did not find a parameter combination that yielded a correctly converging spectrum with essential boundary conditions.
    The spectra obtained with natural boundary conditions were much more stable.

    \item \textbf{Alternative methods for imposing essential boundary conditions:} We tested a Lagrange multiplier formulation, in which the essential boundary condition was approximated using a Lagrange multiplier instead of Nitsche's method. This did not improve the results.

    \item \textbf{High-order geometry and quadrature:}
    To test whether the piecewise linear geometric approximation is the cause of the errors in the eigenspectra, we repeated the computations in \Cref{subsec:sphere} using the quadratic level-set representation of the sphere and the high-order cut-quadrature algorithm of \cite{saye_high-order_2022} for the cut-volume, interface, and Nitsche terms. This did not improve the eigenspectrum quality, so the piecewise-planar approximation of the boundary does not appear to be the main cause in this case.

\end{itemize}

\subsubsection{Spherical shell with nontrivial topology}\label{sec:sphereshell}
We next consider a geometry with nontrivial topology: a spherical shell.
Let
\begin{align}
    \Omega
    =\left\{x\in\RR^3:
      \frac{\pi}{5}<|\bm{x}-\bm{c}|<\frac{\pi}{3}\right\},
    \qquad
    \bm{c}=\left(\frac{\pi}{2},\frac{\pi}{2},\frac{\pi}{2}\right).
\end{align}
The shell has second Betti number $b_2(\Omega)=1$. A vector proxy for its harmonic $2$-form is
\begin{align}
    \mathfrak h(\bm{x})=\frac{\bm{x}-\bm{c}}{|\bm{x}-\bm{c}|^3}.
\end{align}
Since the spherical shell has nontrivial topology, the continuous problem contains a nontrivial harmonic subspace. To isolate the positive eigenvalue spectrum, we impose orthogonality to the corresponding harmonic $2$-form. Thus, for all three formulations, we impose the $L^2(\Omega)$ orthogonality constraint
\begin{align}
    (\bfu_h,\mathfrak h_h)_\Omega=0,
\end{align}
where $\mathfrak h_h$ is the interpolant of $\mathfrak h$ in the corresponding discrete space.
The fitted and unfitted meshes have size $h=\pi/24$.

Separation of variables allows the first rotational eigenvalue clusters to be computed accurately from scalar equations involving spherical Bessel functions:
\begin{align}
   3.025801\quad(\text{multiplicity }3),\qquad
   8.995424\quad(\text{multiplicity }5),\qquad
   17.751345\quad(\text{multiplicity }7).
\end{align}
The reference and computed spectra for the PMC shell are compared in \Cref{tab:shell_eigenvalues}.

\begin{table}[pos=ht]
    \centering
    \resizebox{\textwidth}{!}{
    \begin{tabular}{c@{\quad}cc@{\quad}cc@{\quad}cc}
        \toprule
        Reference
        & Wave (FEM) & Wave (CutFEM)
        & Kikuchi (FEM) & Kikuchi (CutFEM)
        & Three-field (FEM) & Three-field (CutFEM) \\ \midrule
        3.025801   & 2.977002  & 0.299309  & 2.977002  & 0.212022  & 3.068716  & 3.198859 \\
        3.025801   & 2.978301  & 1.344826  & 2.978301  & 0.481078  & 3.069114  & 3.256000 \\
        3.025801   & 2.980762  & 1.636466  & 2.980762  & 0.725009  & 3.070983  & 3.279215 \\
        8.995424   & 8.843978  & 2.042401  & 8.843978  & 0.752972  & 9.105509  & 9.237642 \\
        8.995424   & 8.847982  & 2.223798  & 8.847982  & 0.999151  & 9.107534  & 9.299214 \\
        8.995424   & 8.852848  & 3.285141  & 8.852848  & 1.178514  & 9.110033  & 9.438744 \\
        8.995424   & 8.857946  & 3.669848  & 8.857946  & 1.351233  & 9.110537  & 9.624120 \\
        8.995424   & 8.861359  & 3.709220  & 8.861359  & 1.749046  & 9.114307  & 9.784617 \\
        17.751345  & 17.413421 & 4.160087  & 17.413421 & 1.872101  & 17.916897 & 17.600353 \\
        17.751345  & 17.436908 & 4.179247  & 17.436908 & 2.334008  & 17.919651 & 17.646591 \\
        17.751345  & 17.453181 & 4.698472  & 17.453181 & 2.748937  & 17.923876 & 18.046023 \\
        \bottomrule
    \end{tabular}}
    \caption{Reference eigenvalues and the eleven smallest positive eigenvalues for the PMC shell at $h=\pi/24$. The computed fields satisfy $(\bfu_h,\mathfrak h_h)_\Omega=0$. Zero eigenvalues are omitted.}
    \label{tab:shell_eigenvalues}
\end{table}

The fitted Wave and Kikuchi methods again have exactly the same positive spectrum. They resolve the multiplicities $3$, $5$, and $7$, and lie below the reference values on this mesh. The fitted three-field values lie slightly above the same clusters.
Similarly to \Cref{subsec:sphere}, the unfitted three-field method again identifies the clusters correctly, while the unfitted Wave and Kikuchi formulations fail.

\begin{remark}[Reversed boundary conditions]\label{rem:reversed}
To investigate whether the observed spectral discrepancies are related to the formulation-dependent treatment of the boundary conditions, we repeat the unfitted computations with the PMC condition $\bfn\times\bfu=\bm{0}$ replaced by the PEC condition
\begin{align}
\bfn\times\curl\bfu=0,
\qquad
\bfn\cdot\bfu=0.
\label{eq:bc2}
\end{align}
The continuous eigenvalue problem has the same eigenvalues, but for these boundary conditions, the roles of the natural and essential boundary conditions are reversed between the methods; see \Cref{tab:bcs}.
These conditions are natural for the Wave formulation, and they also arise naturally in the Kikuchi eigenvalue formulation after imposing the divergence constraint. The corresponding continuous Kikuchi multiplier space is $H^1(\Omega)/\RR$.  In contrast, the three-field formulation requires the traces $\bfn\times\bfxi=0$ and $\bfn\cdot\bfu=0$ imposed weakly using Nitsche's method.

For these boundary conditions, the harmonic space is trivial, so the orthogonalization used in the previous experiment is not required.

The results are shown in \Cref{tab:shell_absolute_eigenvalues}. Here the Wave and Kikuchi methods recover the expected clusters, while the three-field spectrum contains additional modes.

\begin{table}[pos=htbp]
    \centering
    \begin{tabular}{c@{\qquad}ccc}
      \toprule
      Reference & Wave (CutFEM) & Kikuchi (CutFEM) & Three-field (CutFEM) \\ \midrule
      3.025801  & 3.198859  & 3.195362  & 3.168284 \\
      3.025801  & 3.256000  & 3.254811  & 3.482888 \\
      3.025801  & 3.279215  & 3.276921  & 3.538391 \\
      8.995424  & 9.238673  & 9.230302  & 3.812741 \\
      8.995424  & 9.299214  & 9.290223  & 4.186515 \\
      8.995424  & 9.438940  & 9.431554  & 4.809465 \\
      8.995424  & 9.624120  & 9.617284  & 5.057282 \\
      8.995424  & 9.785213  & 9.783100  & 5.535900 \\
      17.751345 & 17.600353 & 17.587055 & 6.770485 \\
      17.751345 & 17.646591 & 17.634073 & 6.811357 \\
      17.751345 & 18.046023 & 18.028530 & 6.891366 \\
        \bottomrule
    \end{tabular}
    \caption{Reference eigenvalues and the eleven smallest positive eigenvalues for the spherical shell with reversed boundary conditions at $h=\pi/24$. The roles of the natural and essential boundary conditions reverse relative to \Cref{tab:shell_eigenvalues}, and the three-field spectrum is inaccurate.}
    \label{tab:shell_absolute_eigenvalues}
\end{table}

With these reversed boundary conditions, the unfitted Wave and Kikuchi discretizations recover the correct eigenvalue clusters whereas the three-field formulation exhibits additional modes; see \Cref{tab:shell_absolute_eigenvalues}. Thus, reversing the boundary conditions also reverses which formulations produce accurate spectra: the Wave and Kikuchi formulations perform well when the boundary conditions are natural, whereas the three-field formulation performs well for the PMC condition. This further supports our conclusion that the spectral behaviour of the unfitted discretizations depends strongly on how the boundary conditions enter the formulation.

For the tested cases, refinement and parameter tuning do not remove the spectral errors associated with imposing essential boundary conditions on the cut boundary. We note that imposing boundary conditions on cut elements may also affect degrees of freedom located in the interior of the physical domain. This differs from the fitted case, where the boundary of the mesh coincides with the physical boundary, so that imposing essential boundary conditions does not directly constrain interior degrees of freedom.

\end{remark}

\subsection{Convergence tests on a sphere}\label{sec:sphere}

In this example we study the presented methods for the Maxwell source problem \eqref{eqs:maxwell_e_wave_equation}, inspired by Example 5 in \cite{yang2022maxwellcutfem}. Let
\begin{align}
 \Omega = B_R(\bm{c}), \qquad R = 0.35, \qquad \bm{c} = (0.5,0.5,0.5),
\end{align}
and take $k=1$ and $\veps=\mu=1$. For the unfitted methods the sphere is represented by the level set function
\begin{align}
 \phi(\bm{x}) = |\bm{x}-\bm{c}|^2-R^2, \qquad \Omega = \{\bm{x} : \phi(\bm{x}) < 0\},
\end{align}
which cuts elements from a background mesh of the unit cube $[0,1]^3$. For the fitted and unfitted computations we use the same mesh sizes, $h = 0.2,\ 0.1,\ 0.05,\ 0.025$. The background meshes for the unfitted methods are uniform, whereas the fitted methods use unstructured tetrahedral meshes of the ball generated with Gmsh \cite{geuzaine2009gmsh}.

The electric field is chosen purely imaginary, and we write $\bfomeg = i\bfomeg_I$ with $\bfomeg_I$ real valued. We manufacture the solution from
\begin{align}\label{eq:sphere_omega}
 \bfomeg_I = \big(\sin(\pi y)\sin(\pi z),\ \sin(\pi x)\sin(\pi z),\ \sin(\pi x)\sin(\pi y)\big),
\end{align}
which satisfies $\div\bfomeg_I = 0$ and $\curl\curl\bfomeg_I = 2\pi^2\bfomeg_I$. The remaining fields follow from \eqref{eqs:maxwell} and \eqref{eq:xi}:
\begin{align}
 \bfu &= -k^{-1}\curl\bfomeg_I, \label{eq:sphere_u}\\
 \bfxi &= \vepsi\mui\curl\bfu = -\frac{2\pi^2}{\veps\mu k}\,\bfomeg_I, \label{eq:sphere_xi}\\
 \bm{j} &= -\frac{2\pi^2-\veps\mu k^2}{\mu k}\,\bfomeg_I. \label{eq:sphere_j}
\end{align}
In particular $\div\bfu = 0$, as required by \eqref{eq:e_divcond}.

Unlike the physical source problem, in which the multiplier vanishes identically, the manufactured multiplier is chosen as
\begin{align}\label{eq:sphere_p}
 p = \phi = |\bm{x}-\bm{c}|^2 - R^2.
\end{align}
The multiplier vanishes on $\partial\Omega$, as required by the natural pressure boundary condition in the unfitted three-field formulation. However, its gradient is not zero. To use the same current $\bm{j}$ in all three formulations, we introduce the source term $\bm{f}_p:=\nabla p$. In the Kikuchi formulation, $(\bm{f}_p,\bfv)_\Omega$ is added to the right-hand side of the first equation in \eqref{eqs:kikuchi_source_fem} and \eqref{eqs:kikuchi_source_cutfem}. In the three-field source problem, $(\bm{f}_p,\bfv)_\Omega$ is added to the right-hand side of the second equation in \eqref{eqs:3field_source_fem} and \eqref{eqs:3field_source_cutfem}. Since this manufactured $p$ does not have zero mean, the fitted three-field computation sets $(p_h,1)_\Omega=(p,1)_\Omega$ in the scalar mean constraint.

The boundary conditions are those of \Cref{tab:bcs}: the data $\bm{g}$ and $g_n$ are taken as the traces $\bfn\times\curl\bfu$ and $\bfu\cdot\bfn$ of the exact solution \eqref{eq:sphere_u}. We take $\lambda_{\bfxi}=\lambda_{\bfu}=10$ and all dimensionless ghost-penalty parameters equal to one.

The three-field formulation solves for $\bfu$ and $\bfxi$, after which $\bfomeg_I$ is evaluated algebraically from $\bfomeg_I=-k^{-1}(\bfxi-\varepsilon^{-1}\bm{j})$; see \eqref{eq:postprocess_efield}. In the wave and Kikuchi formulations, the electric field is obtained by the $L^2$ projection described in \Cref{rem:get-magnetic}.

\begin{figure}[pos=htbp]
 \centering
 \includegraphics[width=1\textwidth]{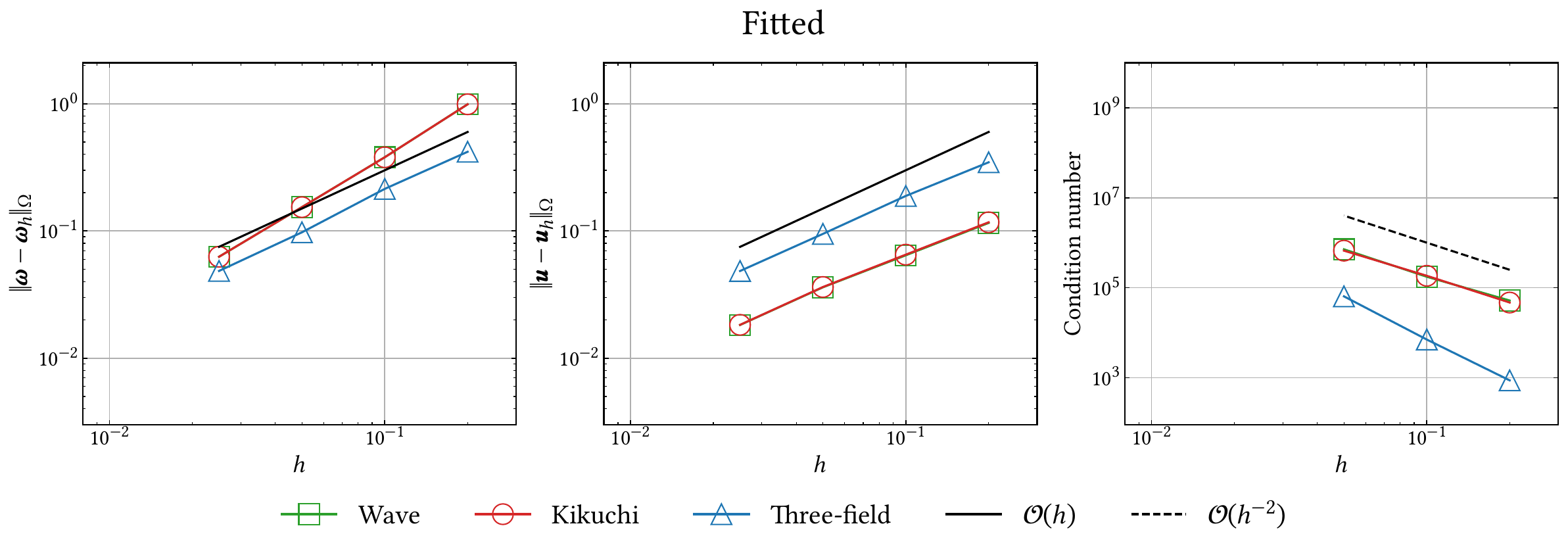}
 \caption{\Cref{sec:sphere}: Convergence of the $L^2$-norm of the error in the electromagnetic fields and the condition number versus mesh size $h$ for the fitted case.}
    \label{fig:sphere_fitted}
\end{figure}

\begin{figure}[pos=htbp]
 \centering
 \includegraphics[width=1\textwidth]{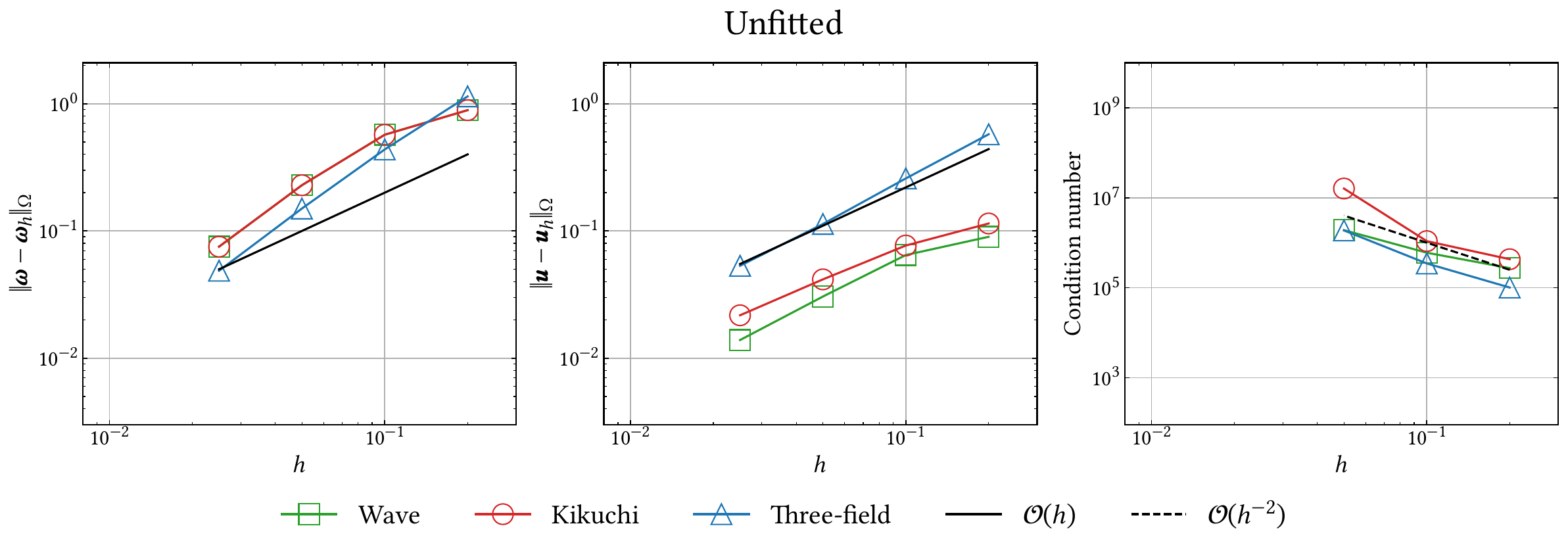}
 \caption{\Cref{sec:sphere}: Convergence of the $L^2$-norm of the error in the electromagnetic fields and the condition number versus mesh size $h$ for the unfitted case.}
    \label{fig:sphere_unfitted}
\end{figure}

The fitted and unfitted results are shown in \Cref{fig:sphere_fitted,fig:sphere_unfitted}. All three formulations exhibit the expected first-order convergence in both the fitted and unfitted discretizations, for both the electric field and the magnetic flux density.
In the fitted three-field method both essential traces are imposed strongly, whereas in the unfitted method they are imposed by the terms in \eqref{eqs:3field_source_cutfem}. The source boundary condition is natural in both the wave and Kikuchi formulations.

The condition numbers are estimated with MATLAB's \texttt{condest}. The fitted Wave and Kikuchi matrices exhibit approximately $h^{-2}$ growth over the computed mesh sizes, while the three-field matrix grows faster. The estimates depend on the scaling of the mixed finite element bases and on the penalty and stabilization parameters, so we regard these results as descriptive rather than quantitative comparisons.  The three-field system matrices become very large and we are unable to compute the condition numbers for the last refinement level with our current computational resources.

We also monitor $\max_{K\in\mcT_h}\|\div(\bfu_h|_K)\|_{L^\infty(K\cap\Omega)}$ in \Cref{tab:max-divergence}. The elementwise divergence is zero
for the lowest-order Nédélec solutions by construction. For the three-field solution, it is zero up to machine precision.
Since the three-field flux $\bfu_h\in H^{\dive}(\Omega)$, this also implies that its divergence vanishes globally up to machine precision.
\begin{table}[pos=ht]
    \centering
    \begin{tabular}{c@{\qquad}ccc}
      \toprule
       $h$ & Wave & Kikuchi & Three-field \\ \midrule
       $0.2$ & 0 & 0 & 4.730690e-14\\
       $0.1$ & 0 & 0 & 2.798013e-13\\
       $0.05$ & 0 & 0 & 1.093770e-12 \\
        \bottomrule
    \end{tabular}
    \caption{\Cref{sec:sphere}: The divergence $\max_{K\in\mcT_h}\|\div(\bfu_h|_K)\|_{L^\infty(K\cap\Omega)}$ for the three CutFEM methods.}
    \label{tab:max-divergence}
\end{table}

\section{Conclusion}\label{sec:conclusion}

We have studied fitted and cut finite element discretizations of the time-harmonic Maxwell equations using three formulations: the standard edge-based Wave formulation \eqref{eqs:e_variational}, the mixed Kikuchi formulation \eqref{eqs:kikuchi_variational}, and the three-field formulation \eqref{eqs:3f_variational}. Their unfitted counterparts are stabilized using ghost-penalty terms, with mixed stabilization terms in the three-field formulation to preserve its discrete divergence structure also in the unfitted setting.

For the source problem, all three methods converge with the expected order. The Wave and Kikuchi solutions are elementwise divergence-free, while the three-field method produces an $H^{\dive}(\Omega)$-conforming flux whose divergence is zero up to machine precision. The Wave and Kikuchi formulations require an $L^2$ projection to recover the electric field from the computed magnetic flux density, whereas in the three-field formulation the electric field is recovered algebraically from the auxiliary variable $\bfxi_h$.

The fitted eigenvalue experiments show that all three formulations recover the expected eigenvalue multiplicities and provide accurate approximations of the eigenvalues and corresponding eigenspaces. For the unfitted discretizations with CutFEM, however, we observe a strong dependence on how the boundary conditions are treated. When the PMC condition is imposed, the Wave and Kikuchi formulations, for which this condition is essential, exhibit additional eigenmodes and perturbed eigenvalue clusters, together with inaccurate eigenspace approximations, whereas the three-field formulation, for which the condition is natural, accurately reproduces the expected spectrum and provides accurate approximations of the corresponding eigenspaces. When the complementary PEC conditions are considered, the situation is reversed: the Wave and Kikuchi formulations recover the expected eigenvalue clusters, while the three-field formulation exhibits additional modes. These observations are supported by mesh-refinement studies, parameter variations, comparisons with fitted Nitsche discretizations, and experiments using higher-order geometric representations. Together, the results indicate that weakly imposing essential boundary conditions on cut boundaries can significantly affect the
accuracy of both the computed spectra and the corresponding eigenspace approximations in unfitted Maxwell discretizations.

For both PMC and PEC boundary conditions considered here, at least one of the formulations treats the boundary condition naturally, and these formulations provide accurate spectra in our numerical experiments.

Moreover, an important feature of the three-field formulation is its $H^{\dive}(\Omega)$-conforming approximation of the magnetic flux density and the resulting globally meaningful satisfaction of the discrete divergence constraint. Preserving this structure in the presence of an unfitted boundary is therefore an important aspect of the discretization.

Future studies involve developing ways of imposing essential boundary conditions for Maxwell eigenvalue problems on unfitted meshes in a way that accurately recovers the eigenspectrum.








\section*{Code availability}
The code for reproducing the numerical experiments is found in the CutFEM-Library available on Github at \url{https://github.com/CutFEM/CutFEM-Library}, under GNU General Public License v3.0 or later,
and archived on Zenodo (version 1.0.0, \url{https://doi.org/10.5281/zenodo.25559856}) \cite{cutfem_maxwell}.

The C++ source code is in \texttt{cpp/example/maxwell/}, and the Python script \texttt{python/maxwell/reproduce.py} reproduces the tables above. The data and figure scripts are in \texttt{data/maxwell} and the domain-fitted meshes are in \texttt{meshes/maxwell}.

\section*{Data availability} The data underlying the tables and figures (eigenvalues, eigenspace angles, tables and the scripts for the figures) are included in the archive cited above, in \texttt{data/maxwell}.

\section*{Acknowledgments}
The authors warmly thank Prof. Lars Jonsson, KTH, for his valuable input regarding the physics of the resonant cavity problem.

Funding: This work was supported by the Swedish Research Council Grant Nos.~2018-04192 and 2022-04808, Wallenberg Academy Fellow Grants KAW 2019.0190 and KAW 2024.0234, and by the European Union (ERC Synergy, NEMESIS, project number 101115663).

\printcredits

\bibliographystyle{siamplain}

\bibliography{ref}



\end{document}